\documentclass{article}
\usepackage{graphicx} 
\usepackage{amsmath}
\usepackage{amsfonts}
\usepackage{amsthm}
\usepackage{geometry}
\usepackage{enumerate}
\usepackage{xcolor}
\usepackage{hyperref}

\DeclareMathOperator{\tr}{tr}
\DeclareMathOperator{\divergence}{div}

\newtheorem{theorem}{Theorem}[section]

\newtheorem{remark}[theorem]{Remark}

\newtheorem{assumption}[theorem]{Assumption}
\newtheorem{corollary}[theorem]{Corollary}

\title{On the fixed-point problem in mean field games of control}
\author{Mengzhen Li\thanks{Department of Mathematics, City University of Hong Kong, Hong Kong SAR, China 
  (\href{mail to:mengzhli@cityu.edu.hk}{mengzhli@cityu.edu.hk}).}
\and Huafu Liao\thanks{School of Mathematical Sciences, Dalian University of Technology, China 
  (\href{mail to:hfliao@dlut.edu.cn}{hfliao@dlut.edu.cn}).}
\and Xintian Liu\thanks{School of Mathematical Sciences, Dalian University of Technology, China
  (\href{mail to:xtliu@dlut.edu.cn}{xtliu@dlut.edu.cn}).}
\and Chenchen Mou\thanks{Department of Mathematics, City University of Hong Kong, Hong Kong SAR, China 
  (\href{mail to:chencmou@cityu.edu.hk}{chencmou@cityu.edu.hk}).}
  }
\date{}

\begin{document}

\maketitle

\begin{abstract}
    We study the fixed-point equation arising from the consistency condition in mean field games of control, where the interaction depends on the joint law of the state and control. Under either strong displacement monotonicity in the control variable or a control-law contraction condition, we establish existence and uniqueness of the fixed point. This defines a map $\Phi$ from the joint law of state and momentum to the consistent joint law of state and control, and we prove that $\Phi$ is $\mathrm{W}_1$-Lipschitz continuous. Under suitable smoothness and derivative bounds on data, we prove that for a scalar function $f$ of measure, $f\circ\Phi$ inherits the differentiability in measure from $f$. As an application, we give sufficient conditions on the Lagrangian and terminal cost that allow an existing global classical well-posedness theorem for MFGC master equation to be applied.
\end{abstract}


\noindent\textbf{MSCcodes.} 35R15, 49N80, 60H30, 91A16

\section{Introduction}
The mean field games (MFG) theory, introduced independently by Lasry-Lions \cite{lasry2006jeux-i,lasry2006jeux-ii,lasry2007mean} and Huang-Caines-Malham\'{e} \cite{huang2007large, huang2006large}, study the asymptotic behavior of differential games with many players. In the classical MFG framework, interactions occur only through the distribution of the state variable. As a natural extension, the mean field games of control (MFGC) allow the mean‑field coupling to also depend on the distribution of the control. The following master equation, satisfied by the value function, is the central research object in MFGC theory:
\begin{equation}
\label{master equation}
\begin{gathered}
    \mathcal{L}V(t,x,\mu):=\partial_t V+\frac{\sigma^2+\sigma_0^2}{2}\tr(\partial_{xx}V)+H(x,\partial_x V,\rho)+\mathcal{M}V=0,\\
    V(T,x,\mu)=G(x,\mu),\quad\text{where}\\
    \mathcal{M}V(t,x,\mu):=\tr\Big(\bar{\tilde{\mathbb{E}}}\Big[\frac{\sigma^2+\sigma_0^2}{2}\partial_{\tilde{x}\mu}V(t,x,\mu,\tilde{\xi})+\sigma_0^2\partial_{x\mu}V(t,x,\mu,\tilde{\xi})+\frac{\sigma_0^2}{2}\partial_{\mu\mu}V(t,x,\mu,\bar{\xi},\tilde{\xi})\\
    +\partial_{\mu}V(t,x,\mu,\tilde{\xi})\partial_p H^{\top}\big(\tilde{\xi},\partial_x V(t,\tilde{\xi},\mu),\rho\big)\Big]\Big),\quad \rho=\big(id,\partial_p H(\cdot,\partial_x V(t,\cdot,\mu),\rho)\big)\#\mu.
\end{gathered}
\end{equation}
Here $\sigma,\,\sigma_0$ represent the intensity of idiosyncratic noise and common noise respectively; the derivative with respect to the measure variable should be understood in the sense of L-derivative; $\tilde{\xi},\bar{\xi}$ are independent random variables with law $\mu$, and $\bar{\tilde{\mathbb{E}}}$ is the expectation on $\tilde{\xi}$ and $\bar{\xi}$.
\par An alternative research object is the MFGC system, which is a forward-backward stochastic partial differential equation (FBSPDE):
\begin{equation}
\label{MFGC system}
\left\{\begin{aligned}
    &\mathrm{d}\mu_t(x)=\Big[\frac{\sigma^2+\sigma_0^2}{2}\mathrm{tr}(\partial_{xx}\mu_t(x))-\divergence\big(\mu_t(x)\partial_p H(x,\partial_x v(t,x),\rho_t)\big)\Big]\,\mathrm{d}t-\sigma_0\partial_x\mu_t(x)\cdot \mathrm{d}B_t^0,\\
    &\mathrm{d}v(t,x)=w(t,x)\cdot \mathrm{d}B_t^0-\Big[\frac{\sigma^2+\sigma_0^2}{2}\tr(\partial_{xx}v(t,x))+\sigma_0\tr(\partial_x w(t,x))+H(x,\partial_x v(t,x),\rho_t)\Big]\mathrm{d}t,\\
    &\rho_t=\big(id,\partial_p H(\cdot,\partial_x v(t,\cdot),\rho_t)\big)\#\mu_t,\quad\mu_{t_0}=\mathcal{L}(\xi),\quad v(T,x)=G(x,\mu_T).
\end{aligned}\right.
\end{equation}
The master equation \eqref{master equation} is associated to the above MFGC system by the relation $v(t,x)=V(t,x,\mu_t)$. In general, it is more difficult to study the master equation than the MFGC system. Specifically, a classical solution $V$ to the master equation requires its differentiability in the measure variable, which makes it possible to describe how the value changes in terms of the population background.
\par Compared with classical MFG, a new feature in both MFGC master equation \eqref{master equation} and MFGC system \eqref{MFGC system} is the fixed-point equation, which we can isolate in the following form: for any given square-integrable measure $\nu=\mathcal{L}(X,P)\in\mathcal{P}_2(\mathbb{R}^d\times\mathbb{R}^d)$, we seek $\rho=\Phi(\nu)$ satisfying
\begin{equation}\label{fixed-point equation introduction}
    \rho=\mathcal{L}\big(X,\partial_p H(X,P,\rho)\big).
\end{equation}
This fixed-point equation arises from the consistency condition. It ensures that the mean‑field term is exactly the one induced by the players’ equilibrium states and strategies. A key feature distinguishing MFGC from classical MFG is that its consistency condition involves the law of the control (the second marginal term $\partial_p H$), and this additional coupling is precisely the source of the major new difficulties in the analysis of MFGC. 
\par Concentrating on the fixed-point equation \eqref{fixed-point equation introduction}, we have two important questions:
\begin{enumerate}
    \item For every $\nu$, does the fixed-point equation admit a unique solution $\Phi(\nu)$, and how continuously does this solution depend on $\nu$?
    \item If the data depend smoothly on the joint law, does the effective coefficient obtained after solving the fixed point preserve this measure regularity? More explicitly, given a function $f$ on the measure space, does $f\circ\Phi$ inherit the regularity of $f$?
\end{enumerate}
The first question appears naturally to formulate the MFGC master equation or the MFGC system, and the second question is an essential step in the classic solution theory for the MFGC master equation. Indeed, after solving a unique fixed point $\Phi(\nu)$, the effective coefficient in the master equation \eqref{master equation} becomes
\begin{equation}\label{introduction hat H}
    \widehat{H}(x,p,\nu):=H(x,p,\Phi(\nu)).
\end{equation}
To analyze the classical solutions, it requires to differentiate $\widehat{H}$ with respect to $\nu$. This motivates us to study the differentiability of functions with the form $f\circ\Phi$.
\par There are some literature on MFGC answering the first question, which concentrated on the existence, uniqueness and continuity results. We refer to \cite{gomes2014existence,kobeissi2022classical,li2026unification} for results under smallness assumptions, which lead to an appropriate contraction map. In \cite{cardaliaguet2018trade,kobeissi2022monotonous}, the authors worked with the Lasry-Lions monotonicity, which serves as a common structural assumption in MFG/MFGC theory. Differently, \cite{jackson2025quantitative,jackson2026unconditional} studied the fixed-point equation under a strong displacement monotonicity condition. Another perspective is to consider the aggregative models, where the interaction depends on the law of control through a finite-dimensional statistic; see e.g. \cite{bonnans2021schauder,graber2023master}.
\par However, there are few literature on the second question, which is crucial to the analysis of master equation. We refer to \cite{graber2023master} for differentiability result under a special aggregate structure. In \cite{li2026unification}, the authors proposed a smallness condition such that the fixed-point map $\Phi$ is $\mathrm{W}_1$-Lipschitz continuous, so the effective Hamiltonian could inherit the Lipschitz continuity in measure, which contributed to their studies on weak solutions. Moreover, in \cite{jackson2026unconditional}, the authors studied the derivative of the finite-dimensional fixed-point map, which benefited from Rademacher’s theorem. Much less is known about the regularity for the measure-valued map $\Phi$ or the effective Hamiltonian $\widehat{H}$, for arbitrary joint input laws in general MFGC models. Without analyzing the fixed point, some analysis begins after the fixed-point equation has been solved and suitable regularity of the resulting effective coefficients has been established. We refer to \cite{mou2022propagation,liu2026global} for global well-posedness results of MFGC master equation, where the authors imposed smooth assumptions on $\widehat{H}(x,p,\nu)$ in $\nu$ so that the fixed-point difficulty was overcome. In this paper, we will supply sufficient conditions under which these fixed-point assumptions can be verified. 
\par We first establish existence, uniqueness, and $\mathrm{W}_1$-Lipschitz continuity of the fixed-point map $\Phi$ under two alternative conditions: strong displacement monotonicity in the control variable and a control-law contraction condition. Our main regularity result concerns scalar functions of the fixed point. We prove that, under suitable smoothness and boundedness assumptions, $f\circ\Phi$ inherits Lions-differentiability from $f$, as well as boundedness and jointly continuity of the derivative. This inheritance of regularity also holds for higher order derivatives under stronger assumptions.
\par The proof is based on the control equation $\partial_a L(X,\alpha,\mathcal{L}(X,\alpha))+P=0$ on the space of square-integrable random variables. Strong monotonicity gives existence and uniqueness through a monotone operator argument. To study differentiability, we compare the actual increment of the control with the solution of the linearized equation. The main difficulty is that the required estimate for the Taylor remainder is available in $L^1$, while the perturbations are measured in $L^2$. We overcome this by proving that the inverse adjoint operator is bounded on $L^\infty$. This gives differentiability of the composition and an explicit representation formula of the derivative. On the other hand, the contraction condition also provides the inverse estimates needed for the same argument. We also extend the monotonicity approach by applying a bounded invertible linear operator to the control equation.
\par Finally, we apply these results to the effective Hamiltonian $\widehat{H}(x,p,\nu)=H(x,p,\Phi(\nu))$. With additional regularity and monotonicity conditions on the primitive data $L$ and $G$, we verify the assumptions of an existing global classical well-posedness theorem for MFGC master equations in \cite{liu2026global}. This application makes the fixed-point and regularity requirements of that theorem verifiable from the primitive data.
\par The remainder of this manuscript is organized as follows. In Section 2, we give the basic knowledge on space of probability measure and the main assumptions throughout this paper, In Section 3 and 4, we prove the existence, uniqueness, stability of the fixed point, and the inheritance of regularity property as the main results, under two different structural assumptions, respectively. In Section 5, we give the application of our results to classical solution theory for MFGC master equation.
\section{Preliminaries}

\subsection{Space of probability measure}
\par Throughout the paper, we fix a probability space $(\Omega,\mathcal{F},\mathbb{P})$ rich enough. For any $p\geq 1$, $\mathcal{G}\subset\mathcal{F}$, let $\mathbb{L}^p(\mathcal{G};\mathbb{R}^d)$ denote the space of $\mathbb{R}^d$-valued, $\mathcal{G}$-measurable, $p$-integrable random variable $X$, with the norm $\|X\|_p:=\mathbb{E}[|X|^p]^{1/p}$. For $p\geq 1$, let $\mathcal{P}_p(\mathbb{R}^d)$ denote the space of probability measure on $\mathbb{R}^d$ with finite $p$-moment, and equipped with $p$-Wasserstein distance $\mathrm{W}_p$. The $p$-Wasserstein distance on $\mathcal{P}_p(\mathbb{R}^d)$ is defined by: for any $\mu,\nu\in\mathcal{P}_p(\mathbb{R}^d)$,
\begin{equation}
    \mathrm{W}_p(\mu,\nu):=\inf\Big\{\|X-Y\|_p: \text{ random variables } X,Y\text{ with }\mathcal{L}(X)=\mu,\,\mathcal{L}(Y)=\nu\Big\}.
\end{equation}
For any $\mathcal{G}\subset\mathcal{F}$, $\mu\in\mathcal{P}_p(\mathbb{R}^d)$, let $\mathbb{L}^p(\mathcal{G};\mu)$ denote the space of $X\in\mathbb{L}^p(\mathcal{G};\mathbb{R}^d)$ such that $\mathcal{L}(X)=\mu$. For a $\mathcal{G}$-measurable random variable $X$, we use $\tilde{X}$ to denote its independent copies by extending to product sample space, and use $\tilde{\mathbb{E}}$ to denote the expectations on $\tilde{X}$. 
\par For a function $f:\mathcal{P}_2(\mathbb{R}^d)\rightarrow\mathbb{R}$, by \cite{carmona2018probabilistic}, we say $f$ is Lions-differentiable (L-differentiable) at $\mu\in\mathcal{P}_2(\mathbb{R}^d)$ if there exists a random variable $X$ with law $\mu$, such that the lifted function $\tilde{f}$ is Fr\'{e}chet differentiable at $X$. Here we define the lifted functions on $\mathbb{L}^2(\Omega;\mathbb{R}^d)$ by setting $\tilde{f}(X):=f(\mathcal{L}(X))$. The L-derivative of $f$ is a function $\partial_{\mu}f:\mathcal{P}_2(\mathbb{R}^d)\times\mathbb{R}^d\rightarrow\mathbb{R}^d$ such that for all $\mathbb{R}^d$-valued square-integrable random variables $X,\delta X$, $\mathcal{L}(X)=\mu$
\begin{equation}
    f(\mathcal{L}(X+\delta X))-f(\mu)=\mathbb{E}[\partial_{\mu}f(\mu,X)\cdot\delta X]+o(\|\delta X\|_2).
\end{equation}
Let $C^0(\mathcal{P}_2(\mathbb{R}^d))$ denote the set of continuous functions $f:\mathcal{P}_2(\mathbb{R}^d)\rightarrow\mathbb{R}$, and $C^1(\mathcal{P}_2(\mathbb{R}^d))$ denote the subset of $f\in C^0(\mathcal{P}_2(\mathbb{R}^d))$ such that $\partial_{\mu}f$ exists and is continuous. Moreover, let $C^2(\mathcal{P}_2(\mathbb{R}^d))$ denote the subset of $f\in C^1(\mathcal{P}_2(\mathbb{R}^d))$ such that $\partial_{x\mu}f,\,\partial_{\tilde{x}\mu}f,\,\partial_{\mu\mu}f$ exist and are continuous.

\subsection{Main assumptions}
The data in this paper is given by
\[
    L:\mathbb{R}^d\times\mathbb{R}^d\times\mathcal{P}_2(\mathbb{R}^d\times\mathbb{R}^d)\rightarrow\mathbb{R},\quad H:\mathbb{R}^d\times\mathbb{R}^d\times\mathcal{P}_2(\mathbb{R}^d\times\mathbb{R}^d)\rightarrow\mathbb{R}.
\]
satisfying a dual relation
\begin{equation}\label{dual relation}
    H(x,p,\rho)=\inf_{a\in\mathbb{R}^d}\{p\cdot a+L(x,a,\rho)\}.
\end{equation}
In fact, $L$ and $H$ represent the Lagrangian and Hamiltonian in mean field games of control (MFGC) problem (see e.g. \cite{mou2022propagation,liu2026global}). We first make the following assumptions on regularity and convexity, which are standard in an MFGC setting.
\begin{assumption}\label{basic assumption}
    \begin{enumerate}[(i)]
        \item $\partial_a L$ exists and is uniformly Lipschitz continuous in $(x,a,\rho)$, where the Lipschitz continuity in measure is under $\mathrm{W}_1$.
        \item There exists $c_0>0$ such that for any $x,a_1,a_2\in\mathbb{R}^d$ and $\rho\in\mathcal{P}_2(\mathbb{R}^d\times\mathbb{R}^d)$,
        \begin{equation}\label{L convexity}
            L(x,a_1,\rho)-L(x,a_2,\rho)-\partial_a L(x,a_2,\rho)\cdot(a_1-a_2)\geq\frac{c_0}{2}|a_1-a_2|^2.
        \end{equation}
    \end{enumerate}
\end{assumption}
\begin{remark}
    With Assumptions \ref{basic assumption}, we see that \eqref{dual relation} has a unique minimizer given by $a^*(x,p,\rho)=\partial_p H(x,p,\rho)$. By the dual relation, Assumption \ref{basic assumption} implies that $\partial_p H$ is uniformly Lipschitz continuous in $(x,p,\rho)$, and $H$ is uniformly strictly concave. If we further assume $L\in C^2(\mathbb{R}^d\times\mathbb{R}^d\times\mathcal{P}_2(\mathbb{R}^d\times\mathbb{R}^d))$, \ref{basic assumption} is equivalent to $\partial_{ax}L,\partial_{aa}L,\partial_{a\rho}L$ are uniformly bounded, and $\partial_{aa}L\geq c_0 I_d$.
\end{remark}
For the existence of the fixed point, we also need the following linear growth condition on $\partial_a L$.
\begin{assumption}\label{growth assumption}
    There exists $C>0$, such that for all $x\in\mathbb{R}^d,\,\rho\in\mathcal{P}_2(\mathbb{R}^d\times\mathbb{R}^d)$,
    \begin{equation}
        |\partial_a L(x,0,\rho)|\leq C\Big(1+|x|+M_2(\rho)\Big),
    \end{equation}
    where for $p\geq 1$, $M_p(\rho):=\big(\int_{\mathbb{R}^d\times\mathbb{R}^d}|y|^p\,\rho(dy)\big)^{1/p}$.
\end{assumption}
The following monotonicity condition is crucial to the analysis of the fixed point, which can be viewed as a strong displacement monotonicity of $L$ in the control variable.
\begin{assumption}\label{monotonicity assumption}
    There exists $c_1>0$ such that for all square-integrable random variables $X,\alpha_1,\alpha_2$,
    \begin{equation}\label{strong disp monotonicity}
        \mathbb{E}\Big[\big\langle\partial_a L\big(X,\alpha_1,\mathcal{L}(X,\alpha_1)\big)-\partial_a L\big(X,\alpha_2,\mathcal{L}(X,\alpha_2)\big),\alpha_1-\alpha_2\big\rangle\Big]\geq c_1\mathbb{E}[|\alpha_1-\alpha_2|^2].
    \end{equation}
\end{assumption}
\begin{remark}
    Some papers work with the following Lasry-Lions monotonicity, which is a commonly used structural condition in MFGC theory:
    \begin{equation}\label{LL monotonicity}
        \mathbb{E}\Big[L\big(X,\alpha_1,\mathcal{L}(X,\alpha_1)\big)-L\big(X,\alpha_1,\mathcal{L}(X,\alpha_2)\big)-L\big(X,\alpha_2,\mathcal{L}(X,\alpha_1)\big)+L\big(X,\alpha_2,\mathcal{L}(X,\alpha_2)\big)\Big]\geq 0.
    \end{equation}
    Here it suffices to impose the monotonicity when the state marginals are the same, as observed in \cite[Remark 4.5]{kobeissi2022monotonous}. Under Assumption \ref{basic assumption}, the above Lasry-Lions monotonicity implies \eqref{strong disp monotonicity}, so it is contained in our setting. Indeed, the uniform convexity of $L$ implies
    \begin{equation}
    \begin{gathered}
        L\big(X,\alpha_2,\mathcal{L}(X,\alpha_1)\big)\geq L\big(X,\alpha_1,\mathcal{L}(X,\alpha_1)\big)+\partial_a L\big(X,\alpha_1,\mathcal{L}(X,\alpha_1)\big)\cdot(\alpha_2-\alpha_1)+\frac{c_0}{2}|\alpha_1-\alpha_2|^2,\\
        L\big(X,\alpha_1,\mathcal{L}(X,\alpha_2)\big)\geq L\big(X,\alpha_2,\mathcal{L}(X,\alpha_2)\big)+\partial_a L\big(X,\alpha_2,\mathcal{L}(X,\alpha_2)\big)\cdot(\alpha_1-\alpha_2)+\frac{c_0}{2}|\alpha_1-\alpha_2|^2,
    \end{gathered}
    \end{equation}
    which implies
    \begin{equation}
    \begin{aligned}
        &\mathbb{E}\Big[\big\langle\partial_a L\big(X,\alpha_1,\mathcal{L}(X,\alpha_1)\big)-\partial_a L\big(X,\alpha_2,\mathcal{L}(X,\alpha_2)\big),\alpha_1-\alpha_2\big\rangle\Big]\\
        \geq&c_0\mathbb{E}[|\alpha_1-\alpha_2|^2]\\
        &+\mathbb{E}\Big[L\big(X,\alpha_1,\mathcal{L}(X,\alpha_1)\big)-L\big(X,\alpha_1,\mathcal{L}(X,\alpha_2)\big)-L\big(X,\alpha_1,\mathcal{L}(X,\alpha_2)\big)+L\big(X,\alpha_2,\mathcal{L}(X,\alpha_2)\big)\Big]\\
        \geq&c_0\mathbb{E}[|\alpha_1-\alpha_2|^2]. 
    \end{aligned}
    \end{equation}
\end{remark}
\par Another candidate condition is to assume that the feedback control is a control-law contraction.
\begin{assumption}\label{contraction assumption}
    There exists $\kappa\in(0,1)$ such that for any $x,p\in\mathbb{R}^d$ and square-integrable random variables $X,\alpha_1,\alpha_2$,
        \begin{equation}\label{contraction inequality}
            |\partial_p H\big(x,p,\mathcal{L}(X,\alpha_1)\big)-\partial_p H\big(x,p,\mathcal{L}(X,\alpha_2)\big)|\leq\kappa\mathbb{E}[|\alpha_1-\alpha_2|].
        \end{equation}
\end{assumption}
\begin{remark}
    When $L$ satisfies the strong displacement monotonicity in Assumption \ref{monotonicity assumption}, it automatically satisfies the strict convexity in Assumption \ref{basic assumption}(ii) with $c_0=c_1$. Indeed, for any $x,a_1,a_2\in\mathbb{R}^d$ and $\rho=\mathcal{L}(X_{\rho},\alpha_{\rho})\in\mathcal{P}_2(\mathbb{R}^d\times\mathbb{R}^d)$, setting
    \begin{equation}
        X:=\epsilon x+(1-\epsilon)X_{\rho},\ \alpha_1:=\epsilon a_1+(1-\epsilon)\alpha_{\rho},\ \alpha_2:=\epsilon a_2+(1-\epsilon)\alpha_{\rho}
    \end{equation}
    in \eqref{strong disp monotonicity}, taking $\epsilon\rightarrow 0$, we obtain \eqref{L convexity} for $c_0=c_1$. In contrast, Assumption \ref{basic assumption}(ii) cannot be implied by Assumption \ref{contraction assumption}, so we include the convexity condition for consistency.
\end{remark}
\par In this manuscript, we shall study the existence, uniqueness, and regularity of the fixed-point map under the the above monotonicity condition and contraction condition, respectively.
\section{Strong displacement monotonicity condition}
In this section, we work with the strong displacement monotonicity condition Assumption \ref{monotonicity assumption}. We first fix $\nu:=\mathcal{L}(X,P)\in\mathcal{P}_2(\mathbb{R}^d\times\mathbb{R}^d)$, and show that the fixed-point equation
\begin{equation}\label{fixed-point equation}
    \rho=\mathcal{L}\big(X,\partial_p H(X,P,\rho)\big)
\end{equation}
admits a unique solution $\rho\in\mathcal{P}_2(\mathbb{R}^d\times\mathbb{R}^d)$. 
\begin{theorem}\label{existence theorem}
    Suppose Assumptions \ref{basic assumption}, \ref{growth assumption} and \ref{monotonicity assumption} hold. Then for any $\nu:=\mathcal{L}(X,P)\in\mathcal{P}_2(\mathbb{R}^d\times\mathbb{R}^d)$, the fixed-point equation \eqref{fixed-point equation} admits a unique solution $\rho\in\mathcal{P}_2(\mathbb{R}^d\times\mathbb{R}^d)$.
\end{theorem}
\begin{proof}
    To solve the fixed-point equation \eqref{fixed-point equation} for given $\nu:=\mathcal{L}(X,P)\in\mathcal{P}_2(\mathbb{R}^d\times\mathbb{R}^d)$, we consider the nonlinear operator $T:\,\mathbb{L}^2(\Omega;\mathbb{R}^d)\rightarrow\mathbb{L}^2(\Omega;\mathbb{R}^d)$ defined by
    \begin{equation}
        T(\alpha):=\partial_a L\big(X,\alpha,\mathcal{L}(X,\alpha)\big)+P.
    \end{equation}
    For any $\alpha\in\mathbb{L}^2(\Omega;\mathbb{R}^d)$, by Assumption \ref{growth assumption}, we have
    \begin{equation}\label{T well-defined}
    \begin{aligned}
        \|T(\alpha)\|_2&\leq\|\partial_a L\big(X,\alpha,\mathcal{L}(X,\alpha)\big)\|_2+\|P\|_2\\
        &\leq\|\partial_a L\big(X,0,\mathcal{L}(X,0)\big)\|_2+C\|\alpha\|_2+\|P\|_2\\
        &\leq C(1+\|X\|_2+\|P\|_2+\|\alpha\|_2),
    \end{aligned}
    \end{equation}
    so $T$ is well-defined.
    \par We aim to show that there exists a unique $\alpha\in\mathbb{L}^2(\Omega;\mathbb{R}^d)$ such that $T(\alpha)=0$. In fact, this can be achieved by Browder-Minty theorem. (see e.g. \cite[Theorem 10.49]{renardy2004partial}). By the above estimate \eqref{T well-defined}, it is clear that $T$ maps bounded sets to bounded sets. For $\alpha_1,\alpha_2\in\mathbb{L}^2(\Omega;\mathbb{R}^d)$, we can compute that
    \begin{equation}
    \begin{aligned}
        \|T(\alpha_1)-T(\alpha_2)\|_2&=\|\partial_a L\big(X,\alpha_1,\mathcal{L}(X,\alpha_1)\big)-\partial_a L\big(X,\alpha_2,\mathcal{L}(X,\alpha_2)\big)\|_2\\
        &\leq C\|\alpha_1-\alpha_2\|_2,
    \end{aligned}
    \end{equation}
    so $T$ is a continuous operator. The crucial monotonicity of the operator is guaranteed by Assumption \ref{monotonicity assumption}, which can be rewritten as
    \begin{equation}\label{T monotone}
        \big\langle T(\alpha_1)-T(\alpha_2),\alpha_1-\alpha_2\big\rangle\geq c_1\|\alpha_1-\alpha_2\|_2^2,
    \end{equation}
    that is, $T$ is strongly monotone. The above inequality \eqref{T monotone} also ensures the coercivity, since we have
    \begin{equation}
        \big\langle T(\alpha),\alpha\big\rangle\geq \big\langle T(0),\alpha\big\rangle+c_1\|\alpha\|_2^2\geq c_1\|\alpha\|_2^2-\|T(0)\|_2\|\alpha\|_2.
    \end{equation}
    Therefore, $T$ is a bounded, continuous, coercive and monotone operator and thus $T(\alpha)=0$ admits a solution $\alpha\in\mathbb{L}^2(\Omega;\mathbb{R}^d)$. The strong monotonicity \eqref{T monotone} guarantees the uniqueness.
    \par Let $\rho:=\mathcal{L}(X,\alpha)$. Then $T(\alpha)=0$ and the duality gives that $\alpha=\partial_p H(X,P,\rho)$, so $\rho\in\mathcal{P}_2(\mathbb{R}^d\times\mathbb{R}^d)$ is a solution to \eqref{fixed-point equation}. For the uniqueness, assume there are two solutions $\rho_1,\rho_2\in\mathcal{P}_2(\mathbb{R}^d\times\mathbb{R}^d)$ to \ref{fixed-point equation}. Define $\alpha_i:=\partial_p H(X,P,\rho_i)$. Then \eqref{fixed-point equation} gives $\rho_i=\mathcal{L}(X,\alpha_i)$, so by the duality, we have
    \begin{equation}
        T(\alpha_i)=\partial_a L\big(X,\alpha_i,\mathcal{L}(X,\alpha_i)\big)+P=\partial_a L\big(X,\partial_p H(X,P,\rho_i),\rho_i\big)+P=0.
    \end{equation}
    By the uniqueness of the solution to $T(\alpha)=0$, we obtain $\alpha_1=\alpha_2$, and thus $\rho_1=\rho_2$.
\end{proof}

\begin{remark}\label{comparison with jackson}
    From the above argument, we see that we only require the boundedness of $T(0)$, so Assumption \ref{growth assumption} can be replaced by a weaker one: for any square-integrable random variable $X$, $\partial_a L\big(X,0,\mathcal{L}(X,0)\big)$ is also square-integrable.
    \par In \cite{jackson2025quantitative}, the authors also established an existence and uniqueness result for the fixed-point equation \eqref{fixed-point equation} with a different growth assumption
    \begin{equation}
        |\partial_p H(x,p,\rho)|\leq C\Big(1+|x|+|p|+{M_2(\rho)}^{\frac12}\Big),
    \end{equation}
    which requires $\partial_p H$ to have at most $\frac12$-order growth in $M_2(\rho)$. Under Assumption \ref{basic assumption}, it can be shown that the growth of $\partial_p H$ in $\rho$ is comparable to that of $\partial_a L(x,0,\rho)$. Hence from Assumption \ref{growth assumption}, we see that our method works under a weaker assumption, where the optimizer could have at most linear growth in $M_2(\rho)$.
\end{remark}
\par Once for any $\nu:=\mathcal{L}(X,P)\in\mathcal{P}_2(\mathbb{R}^d\times\mathbb{R}^d)$, the fixed-point equation \eqref{fixed-point equation} admits a unique solution $\rho\in\mathcal{P}_2(\mathbb{R}^d\times\mathbb{R}^d)$, we can define a map $\Phi:\mathcal{P}_2(\mathbb{R}^d\times\mathbb{R}^d)\rightarrow\mathcal{P}_2(\mathbb{R}^d\times\mathbb{R}^d)$ by $\Phi(\nu)=\rho$. 
\par In an MFGC problem, the term $\widehat{H}(x,p,\nu):=H\big(x,p,\Phi(\nu)\big)$ appears in the MFGC system or the master equation (see e.g. \cite{liu2026global}). To investigate the well-posedness of these systems, and further analyze the MFGC problem, it is crucial to figure out the regularities of $H\big(x,p,\Phi(\nu)\big)$ in $\nu$. In this section, we shall prove that $\widehat{H}$ indeed inherits the regularities of $H$, which will contribute to the classical solution theory of MFGC master equation.
\begin{theorem}\label{regularity theorem}
    Suppose Assumptions \ref{basic assumption}, \ref{growth assumption} and \ref{monotonicity assumption} hold. Suppose $L\in C^2(\mathbb{R}^d\times\mathbb{R}^d\times\mathcal{P}_2(\mathbb{R}^d\times\mathbb{R}^d))$ and $f\in C^1(\mathcal{P}_2(\mathbb{R}^d\times\mathbb{R}^d))$ with uniformly bounded $\partial_{\rho}f$. Then $f\circ\Phi\in C^1(\mathcal{P}_2(\mathbb{R}^d\times\mathbb{R}^d))$ with uniformly bounded derivative.
\end{theorem}
\begin{proof}
    We first show that $f\circ\Phi$ is L-differentiable. From Theorem \ref{existence theorem}, we see that for any $\nu\in\mathcal{P}_2(\mathbb{R}^d\times\mathbb{R}^d)$, we have $\Phi(\nu)=\mathcal{L}(X,\alpha)$, where $\alpha\in\mathbb{L}^2(\Omega;\mathbb{R}^d)$ solves
    \begin{equation}\label{equation for alpha}
        \partial_a L\big(X,\alpha,\mathcal{L}(X,\alpha)\big)+P=0.
    \end{equation}
    Hence we may consider the lifted function $\hat{f}:\mathbb{L}^2(\Omega;\mathbb{R}^d)\times\mathbb{L}^2(\Omega;\mathbb{R}^d)\rightarrow\mathbb{R}$ defined by $\hat{f}(X,P):=f\big(\mathcal{L}(X,\alpha)\big)$. Once we can show that $\hat{f}$ is Fr\'{e}chet differentiable, then we have $f\circ\Phi$ is L-differentiable.
    \par In order to show the differentiability of $\hat{f}$, we consider the perturbation $(\delta X,\delta P)\in\mathbb{L}^2(\Omega;\mathbb{R}^d)\times\mathbb{L}^2(\Omega;\mathbb{R}^d)$. Let $\alpha+\delta\alpha\in\mathbb{L}^2(\Omega;\mathbb{R}^d)$ solve the equation
    \begin{equation}\label{equation for delta alpha}
        \partial_a L\big(X+\delta X,\alpha+\delta\alpha,\mathcal{L}(X+\delta X,\alpha+\delta\alpha)\big)+P+\delta P=0.
    \end{equation}
    Since $f\in C^1(\mathcal{P}_2(\mathbb{R}^d\times\mathbb{R}^d))$, we have
    \begin{equation}\label{difference with alpha}
    \begin{aligned}
        &\hat{f}(X+\delta X,P+\delta P)-\hat{f}(X,P)\\
        =&f\big(\mathcal{L}(X+\delta X,\alpha+\delta\alpha)\big)-f\big(\mathcal{L}(X,\alpha)\big)\\
        =&\mathbb{E}\big[\partial_{\rho_1}f\big(\mathcal{L}(X,\alpha),X,\alpha\big)\cdot\delta X+\partial_{\rho_2}f\big(\mathcal{L}(X,\alpha),X,\alpha\big)\cdot\delta\alpha\big]+o(\|\delta X\|_2+\|\delta\alpha\|_2),
    \end{aligned}
    \end{equation}
    where $\partial_{\rho}f=(\partial_{\rho_1}f,\partial_{\rho_2}f)\in\mathbb{R}^d\times\mathbb{R}^d$. To write the above difference in terms of $(\delta X,\delta P)$, we need to derive an estimate for $\delta\alpha$. We can first obtain the following $L^2$-estimate directly from the monotonicity condition in Assumption \ref{monotonicity assumption}:
    \begin{equation}\label{L2 estimate for alpha proof}
    \begin{aligned}
        &c_1\mathbb{E}[|\delta\alpha|^2]\\
        \leq& \mathbb{E}\big[\big\langle\partial_a L\big(X,\alpha+\delta\alpha,\mathcal{L}(X,\alpha+\delta\alpha)\big)-\partial_a L\big(X,\alpha,\mathcal{L}(X,\alpha)\big),\delta\alpha\big\rangle\big]\\
        =&\mathbb{E}\big[\big\langle\partial_a L\big(X+\delta X,\alpha+\delta\alpha,\mathcal{L}(X+\delta X,\alpha+\delta\alpha)\big)-\partial_a L\big(X,\alpha,\mathcal{L}(X,\alpha)\big),\delta\alpha\big\rangle\big]\\
        &-\mathbb{E}\big[\big\langle\partial_a L\big(X+\delta X,\alpha+\delta\alpha,\mathcal{L}(X+\delta X,\alpha+\delta\alpha)\big)-\partial_a L\big(X,\alpha+\delta\alpha,\mathcal{L}(X,\alpha+\delta\alpha)\big),\delta\alpha\big\rangle\big]\\
        \leq& C\mathbb{E}[|\delta P|\cdot|\delta\alpha|+(|\delta X|+\mathbb{E}[|\delta X|])\cdot|\delta\alpha|],
    \end{aligned}
    \end{equation}
    which implies by Young's inequality
    \begin{equation}\label{L2 estimate for alpha}
        \mathbb{E}[|\delta\alpha|^2]\leq C\mathbb{E}[|\delta X|^2+|\delta P|^2].
    \end{equation}
    Taking the difference between \eqref{equation for alpha} and \eqref{equation for delta alpha}, we obtain
    \begin{equation}\label{expansion with alpha}
    \begin{aligned}
        &\partial_{ax}L\big(X,\alpha,\mathcal{L}(X,\alpha)\big)\delta X+\partial_{aa}L\big(X,\alpha,\mathcal{L}(X,\alpha)\big)\delta\alpha+\tilde{\mathbb{E}}\big[\partial_{a\rho_1}L\big(X,\alpha,\mathcal{L}(X,\alpha),\tilde{X},\tilde{\alpha}\big)\delta\tilde{X}\big]\\
        &+\tilde{\mathbb{E}}\big[\partial_{a\rho_2}L\big(X,\alpha,\mathcal{L}(X,\alpha),\tilde{X},\tilde{\alpha}\big)\delta\tilde{\alpha}\big]+\delta P+r(\delta X,\delta\alpha)=0.
    \end{aligned}
    \end{equation}
    Denote $X_t:=X+t\delta X,\,\alpha_t:=\alpha+t\delta\alpha,\,t\in[0,1]$. We have
    \begin{equation}\label{integral for remainder}
    \begin{aligned}
        r(\delta X,\delta\alpha)=&\int_0^1 \Big[\partial_{ax} L\big(X_t,\alpha_t,\mathcal{L}(X_t,\alpha_t)\big)-\partial_{ax}L\big(X,\alpha,\mathcal{L}(X,\alpha)\big)\Big]\delta X\,\mathrm{d}t\\
        &+\int_0^1 \Big[\partial_{aa} L\big(X_t,\alpha_t,\mathcal{L}(X_t,\alpha_t)\big)-\partial_{aa}L\big(X,\alpha,\mathcal{L}(X,\alpha)\big)\Big]\delta\alpha\,\mathrm{d}t\\
        &+\int_0^1\tilde{\mathbb{E}}\Big[\Big(\partial_{a\rho_1}L\big(X_t,\alpha_t,\mathcal{L}(X_t,\alpha_t),\tilde{X}_t,\tilde{\alpha}_t\big)-\partial_{a\rho_1}L\big(X,\alpha,\mathcal{L}(X,\alpha),\tilde{X},\tilde{\alpha}\big)\Big)\delta\tilde{X}\Big]\,\mathrm{d}t\\
        &+\int_0^1\tilde{\mathbb{E}}\Big[\Big(\partial_{a\rho_2}L\big(X_t,\alpha_t,\mathcal{L}(X_t,\alpha_t),\tilde{X}_t,\tilde{\alpha}_t\big)-\partial_{a\rho_2}L\big(X,\alpha,\mathcal{L}(X,\alpha),\tilde{X},\tilde{\alpha}\big)\Big)\delta\tilde{\alpha}\Big]\,\mathrm{d}t.
    \end{aligned}
    \end{equation}
    Using H\"{o}lder's inequality, we have
    \begin{equation}
    \begin{aligned}
        &\mathbb{E}\Big[\big|\partial_{ax}L\big(X_t,\alpha_t,\mathcal{L}(X_t,\alpha_t)\big)-\partial_{ax}L\big(X,\alpha,\mathcal{L}(X,\alpha)\big)\big|\cdot|\delta X|\Big]\\
        \leq&\|\partial_{ax}L\big(X_t,\alpha_t,\mathcal{L}(X_t,\alpha_t)\big)-\partial_{ax}L\big(X,\alpha,\mathcal{L}(X,\alpha)\big)\|_2\|\delta X\|_2.
    \end{aligned}
    \end{equation}
    Since $\partial_{ax}L$ is continuous and bounded, we know $\|\partial_{ax}L\big(X_t,\alpha_t,\mathcal{L}(X_t,\alpha_t)\big)-\partial_{ax}L\big(X,\alpha,\mathcal{L}(X,\alpha)\big)\|_2\rightarrow 0$ as $\|\delta X\|_2,\|\delta\alpha\|_2\rightarrow 0$. Applying the above estimate to each term of \eqref{integral for remainder}, we conclude that
    \begin{equation}
        \mathbb{E}[|r(\delta X,\delta\alpha)|]=o(\|\delta X\|_2+\|\delta\alpha\|_2).
    \end{equation}
    With the $L^2$-estimate \eqref{L2 estimate for alpha}, this further implies
    \begin{equation}\label{estimate for r}
        \mathbb{E}[|r(\delta X,\delta\alpha)|]=o(\|\delta X\|_2+\|\delta P\|_2).
    \end{equation}
    \par Next, we define the linear operator $U:\mathbb{L}^2(\Omega;\mathbb{R}^d)\rightarrow\mathbb{L}^2(\Omega;\mathbb{R}^d)$ by
    \begin{equation}\label{define U}
        U(\beta):=\partial_{aa}L\big(X,\alpha,\mathcal{L}(X,\alpha)\big)\beta+\tilde{\mathbb{E}}\big[\partial_{a\rho_2}L\big(X,\alpha,\mathcal{L}(X,\alpha),\tilde{X},\tilde{\alpha}\big)\tilde{\beta}\big],
    \end{equation} 
    Then \eqref{expansion with alpha} can be rewritten as
    \begin{equation}\label{expansion with alpha rewritten}
        U(\delta\alpha)+r(\delta X,\delta\alpha)=-\partial_{ax}L\big(X,\alpha,\mathcal{L}(X,\alpha)\big)\delta X-\tilde{\mathbb{E}}\big[\partial_{a\rho_1}L\big(X,\alpha,\mathcal{L}(X,\alpha),\tilde{X},\tilde{\alpha}\big)\delta\tilde{X}\big]-\delta P.
    \end{equation}
    \par Note that the monotonicity condition in Assumption \ref{monotonicity assumption} gives the coercivity $\langle U(\beta),\beta\rangle\geq c_1\|\beta\|_2^2$, and Assumption \ref{basic assumption}(i) gives the boundedness. Hence by Lax-Milgram theorem, we know $U$ is invertible on $\mathbb{L}^2(\Omega;\mathbb{R}^d)$ and $\|U^{-1}\|_{2\rightarrow2}\leq c_1^{-1}$, where $\|\cdot\|_{p\rightarrow q}$ denotes the norm of operators from $\mathbb{L}^p(\Omega;\mathbb{R}^d)$ to $\mathbb{L}^q(\Omega;\mathbb{R}^d)$. Therefore, we can define
    \begin{equation}
        \delta\beta:=U^{-1}\Big(-\partial_{ax}L\big(X,\alpha,\mathcal{L}(X,\alpha)\big)\delta X-\tilde{\mathbb{E}}\big[\partial_{a\rho_1}L\big(X,\alpha,\mathcal{L}(X,\alpha),\tilde{X},\tilde{\alpha}\big)\delta\tilde{X}\big]-\delta P\Big).
    \end{equation}
    While $\delta\alpha$ is the actual increment of the solution with the perturbation $(\delta X,\delta P)$, the above $\delta\beta$ is defined to be the solution to a linear equation and can be viewed as the first-order variation. Combining with \eqref{expansion with alpha rewritten}, we have
    \begin{equation}\label{estimate for beta-alpha}
        \delta\beta-\delta\alpha=U^{-1}\big(r(\delta X,\delta\alpha)\big).
    \end{equation}
    \par Since we only have $L^1$-estimate for $r(\delta X,\delta\alpha)$, the $L^2$-estimate for $U^{-1}$ by Lax-Milgram theorem is not enough to deal with \eqref{estimate for beta-alpha}. However, from Assumption \ref{basic assumption} and the representation formula, we can derive a stronger estimate for $U^{-1}$. Let $V:=U^*$ denote the adjoint operator of $U$. Similarly, $V$ is an invertible operator on $\mathbb{L}^2(\Omega;\mathbb{R}^d)$, and $\|V^{-1}\|_{2\rightarrow 2}\leq c_1^{-1}$. For any $\beta,\gamma\in\mathbb{L}^2(\Omega;\mathbb{R}^d)$ satisfying $V(\beta)=\gamma$, from the definition of $U$, we have
    \begin{equation}
        \gamma=V(\beta)=\partial_{aa}L\big(X,\alpha,\mathcal{L}(X,\alpha)\big)\beta+\tilde{\mathbb{E}}\big[\partial_{a\rho_2}L^{\top}\big(\tilde{X},\tilde{\alpha},\mathcal{L}(X,\alpha),X,\alpha\big)\tilde{\beta}\big].
    \end{equation}
    Since $\partial_{aa}L\geq c_0 I_d$, we have
    \begin{equation}
        \beta=\big(\partial_{aa}L\big(X,\alpha,\mathcal{L}(X,\alpha)\big)\big)^{-1}\gamma-\big(\partial_{aa}L\big(X,\alpha,\mathcal{L}(X,\alpha)\big)\big)^{-1}\tilde{\mathbb{E}}\big[\partial_{a\rho_2}L^{\top}\big(\tilde{X},\tilde{\alpha},\mathcal{L}(X,\alpha),X,\alpha\big)\beta\big].
    \end{equation}
    Using the boundedness of $(\partial_{aa}L)^{-1},\partial_{a\rho_2}L$, we obtain
    \begin{equation}
        \|\beta\|_{\infty}\leq C\|\gamma\|_{\infty}+C\|\beta\|_1.
    \end{equation}
    Combining with
    \begin{equation}
        \|\beta\|_1\leq\|\beta\|_2\leq c_1^{-1}\|\gamma\|_2\leq c_1^{-1}\|\gamma\|_{\infty},
    \end{equation}
    we obtain
    \begin{equation}
        \|\beta\|_{\infty}\leq C\|\gamma\|_{\infty}.
    \end{equation}
    This means $V^{-1}|_{\mathbb{L}^{\infty}(\Omega;\mathbb{R}^d)}$ is a bounded operator on $\mathbb{L}^\infty(\Omega;\mathbb{R}^d)$, which further implies $U^{-1}$ is bounded on $\mathbb{L}^1(\Omega;\mathbb{R}^d)$.
    \par Now returning to \eqref{estimate for beta-alpha}, with the estimate \eqref{estimate for r} we conclude
    \begin{equation}
        \|\delta\beta-\delta\alpha\|_1\leq\|U^{-1}|_{\mathbb{L}^1(\Omega;\mathbb{R}^d)}\|_{1\rightarrow 1}\|r(\delta X,\delta\alpha)\|_1=o(\|\delta X\|_2+\|\delta P\|_2).
    \end{equation}
    Then \eqref{difference with alpha} turns to be
    \begin{equation}\label{difference with beta}
    \begin{aligned}
        &\hat{f}(X+\delta X,P+\delta P)-\hat{f}(X,P)\\
        =&\mathbb{E}\big[\partial_{\rho_1}f\big(\mathcal{L}(X,\alpha),X,\alpha\big)\cdot\delta X+\partial_{\rho_2}f\big(\mathcal{L}(X,\alpha),X,\alpha\big)\cdot\delta\beta\big]+o(\|\delta X\|_2+\|\delta P\|_2).
    \end{aligned}
    \end{equation}
    To express the term $\partial_{\rho_2}f\big(\mathcal{L}(X,\alpha),X,\alpha\big)\cdot\delta\beta$ in terms of $(\delta X,\delta P)$, we define
    \begin{equation}\label{define beta nu}
        \beta^{\nu}:=V^{-1}\big(\partial_{\rho_2}f\big(\mathcal{L}(X,\alpha),X,\alpha\big)\big).
    \end{equation}
    Since $\partial_{\rho_2}f$ is uniformly bounded, we have $\beta^{\nu}\in\mathbb{L}^{\infty}(\Omega;\mathbb{R}^d)$. Recalling that $V=U^*$, we have
    \begin{equation}
    \begin{aligned}
        &\mathbb{E}\big[\partial_{\rho_2}f\big(\mathcal{L}(X,\alpha),X,\alpha\big)\cdot\delta\beta\big]\\
        =&\mathbb{E}\big[\beta^{\nu}\cdot\big(-\partial_{ax}L\big(X,\alpha,\mathcal{L}(X,\alpha)\big)\delta X-\tilde{\mathbb{E}}\big[\partial_{a\rho_1}L\big(X,\alpha,\mathcal{L}(X,\alpha),\tilde{X},\tilde{\alpha}\big)\delta\tilde{X}\big]-\delta P\big)\big]\\
    \end{aligned}
    \end{equation}
    Therefore, we conclude that
    \begin{equation}\label{L-derivative}
    \begin{aligned}
        &\hat{f}(X+\delta X,P+\delta P)-\hat{f}(X,P)\\
        =&\mathbb{E}\Big[\Big(\partial_{\rho_1}f\big(\mathcal{L}(X,\alpha),X,\alpha\big)-\partial_{ax}L^{\top}\big(X,\alpha,\mathcal{L}(X,\alpha)\big)\beta^{\nu}-\tilde{\mathbb{E}}\big[\partial_{a\rho_1}L^{\top}\big(\tilde{X},\tilde{\alpha},\mathcal{L}(X,\alpha),X,\alpha\big)\tilde{\beta}^{\nu}\big]\Big)\cdot\delta X\\
        &\qquad-\beta^{\nu}\cdot\delta P\Big]+o(\|\delta X\|_2+\|\delta P\|_2),
    \end{aligned}
    \end{equation}
    which implies $\hat{f}$ is Fr\'{e}chet differentiable at $(X,P)$, and thus $f\circ\Phi$ is L-differentiable at $\nu$. Moreover, the above equation \eqref{L-derivative} also gives a representation formula for the L-derivative of $f\circ\Phi$. 
    \par Finally, we verify that the L-derivative of $f\circ\Phi$ is bounded and jointly continuous. From \eqref{L-derivative}, we see that the key to determine the continuity and boundedness of $\beta^{\nu}$. Recalling the definition of $\beta^{\nu}$, for any $\rho\in\mathcal{P}_2(\mathbb{R}^d\times\mathbb{R}^d)$, we consider the equation for $\beta(\cdot,\cdot,\rho)$,
    \begin{equation}\label{equation for beta}
        \partial_{\rho_2}f(\rho,x,a)=V_{\rho}\big(\beta(\cdot,\cdot,\rho)\big)(x,a),
    \end{equation}
    where the linear operator $V_{\rho}:\mathbb{L}^2(\rho;\mathbb{R}^d)\rightarrow\mathbb{L}^2(\rho;\mathbb{R}^d)$ is defined as
    \begin{equation}
        V_{\rho}\big(\beta(\cdot,\cdot,\rho)\big)(x,a):=\partial_{aa}L(x,a,\rho)\beta(x,a,\rho)+\int_{\mathbb{R}^{2d}}\partial_{a\rho_2}L^{\top}(\tilde{x},\tilde{a},\rho,x,a)\beta(\tilde{x},\tilde{a},\rho)\,\rho(\mathrm{d}\tilde{x},\mathrm{d}\tilde{a}).
    \end{equation}
    Following from a similar coercivity argument, we know that the above equation admits a unique solution $\beta(\cdot,\cdot,\rho)\in\mathbb{L}^2(\rho;\mathbb{R}^d)$ with $\int_{\mathbb{R}^d\times\mathbb{R}^d}\beta(x,a,\rho)\,\rho(\mathrm{d}x,\mathrm{d}a)\leq C$. In fact, from \eqref{equation for beta}, we see that $\beta(\cdot,\cdot,\rho)$ is defined at every $(x,a)$ by
    \begin{equation}\label{pointwise beta}
        \beta(x,a,\rho)=\big(\partial_{aa}L(x,a,\rho)\big)^{-1}\Big[\partial_{\rho_2}f(\rho,x,a)-\int_{\mathbb{R}^{2d}}\partial_{a\rho_2}L^{\top}(\tilde{x},\tilde{a},\rho,x,a)\beta(\tilde{x},\tilde{a},\rho)\,\rho(\mathrm{d}\tilde{x},\mathrm{d}\tilde{a})\Big].
    \end{equation}
    From Assumption \ref{basic assumption}, we also have $|\beta(x,a,\rho)|\leq C$ for all $(x,a,\rho)$. For $\rho=\Phi(\nu)=\mathcal{L}(X,\alpha)$, the definition of $\beta^{\nu}$ gives $\beta^{\nu}=\beta(X,\alpha,\rho)$.
    \par Next we consider the continuity of $\beta(\cdot,\cdot,\cdot)$. For any $\rho_n\rightarrow\rho$ in $\mathcal{P}_2(\mathbb{R}^d\times\mathbb{R}^d)$, we choose $(X_n,\alpha_n)\rightarrow(X,\alpha)$ in $\mathbb{L}^2(\Omega;\mathbb{R}^d)\times\mathbb{L}^2(\Omega;\mathbb{R}^d)$ with law $\rho_n$ and $\rho$. Define the similar operator $V_n$ with $(X_n,\alpha_n)$, the coercivity gives
    \begin{equation}\label{difference beta and betan}
        c_1\|\beta(X_n,\alpha_n,\rho_n)-\beta(X,\alpha,\rho)\|_2^2\leq\big\langle V_n\big(\beta(X_n,\alpha_n,\rho_n)-\beta(X,\alpha,\rho)\big),\beta(X_n,\alpha_n,\rho_n)-\beta(X,\alpha,\rho)\big\rangle,
    \end{equation}
    which implies
    \begin{equation}
    \begin{aligned}
        &\|\beta(X_n,\alpha_n,\rho_n)-\beta(X,\alpha,\rho)\|_2\\
        \leq& C\Big(\|\partial_{\rho_2}f(\rho_n,X_n,\alpha_n)-\partial_{\rho_2}f(\rho,X,\alpha)\|_2+\|(V_n-V)(\beta(X,\alpha,\rho))\|_2\Big)\rightarrow 0.
    \end{aligned}
    \end{equation}
    By the bounded continuous coefficients and the boundedness of $\beta(X,\alpha,\rho)$, we conclude the convergence $\|\beta(X_n,\alpha_n,\rho_n)-\beta(X,\alpha,\rho)\|_2\rightarrow 0$ as $n\rightarrow\infty$. With this convergence, the representation \eqref{pointwise beta} further implies the joint continuity of $\beta(x,a,\rho)$.
    \par By \eqref{L-derivative} and the above identification of $\beta^{\nu}$, we obtain the following jointly continuous representation formula for $\partial_{\nu}(f\circ\Phi)$,
    \begin{equation}\label{representation formula}
    \begin{aligned}
        \partial_{\nu_1}(f\circ\Phi)(\nu,x,p)=&\partial_{\rho_1}f(\rho,x,a)-\partial_{ax}L^{\top}(x,a,\rho)\beta(x,a,\rho)\\
        &-\int_{\mathbb{R}^d\times\mathbb{R}^d}\partial_{a\rho_1}L^{\top}(\tilde{x},\tilde{a},\rho,x,a)\beta(\tilde{x},\tilde{a},\rho)\,\rho(\mathrm{d}\tilde{x},\mathrm{d}\tilde{a}).\\
        \partial_{\nu_2}(f\circ\Phi)(\nu,x,p)=&-\beta(x,a,\rho),
    \end{aligned}
    \end{equation}
    where $\rho:=\Phi(\nu)$ and $a=\partial_p H(x,p,\rho)$. From the representation formula, we also see that the L-derivative is uniformly bounded. Therefore, $f\circ\Phi\in C^1(\mathcal{P}_2(\mathbb{R}^d\times\mathbb{R}^d))$ with uniformly bounded derivative.
\end{proof}

\begin{remark}
    One may try to use standard implicit function theorem to analyze \eqref{equation for alpha}, which requires us to consider the map $F(X,P,\alpha):=\partial_{a}L\big(X,\alpha,\mathcal{L}(X,\alpha)\big)+P$ from $\mathbb{L}^2(\Omega;\mathbb{R}^d)\times\mathbb{L}^2(\Omega;\mathbb{R}^d)\times\mathbb{L}^2(\Omega;\mathbb{R}^d)\rightarrow\mathbb{L}^2(\Omega;\mathbb{R}^d)$. If this is available, one can immediately obtain a Fr\'{e}chet differentiable map $\alpha(\cdot,\cdot):\mathbb{L}^2(\Omega;\mathbb{R}^d)\times\mathbb{L}^2(\Omega;\mathbb{R}^d)\rightarrow\mathbb{L}^2(\Omega;\mathbb{R}^d)$ so that $\hat{f}$ is Fr\'{e}chet differentiable. It seems that the monotonicity in Assumption \ref{monotonicity assumption} provides an invertible derivative $D_{\alpha}F$. However, as we obtain in \eqref{estimate for r}, the estimate for the remainder $r(\delta X,\delta\alpha)$ is available in $L^1$ rather than $L^2$, so $F$ may not be Fr\'{e}chet differentiable as an $L^2$-valued map. In fact, this loss of integrability is compensated by the boundedness assumption, as we consider the differentiability of the composition rather than $\alpha(\cdot,\cdot)$.
\end{remark}
\begin{remark}
    An alternative approach is to investigate the regularity of $\Phi$, and then derive a chain rule to conclude the regularity of $f\circ\Phi$. Since $\Phi:\mathcal{P}_2(\mathbb{R}^d\times\mathbb{R}^d)\rightarrow\mathcal{P}_2(\mathbb{R}^d\times\mathbb{R}^d)$ is map from infinite-dimensional space to infinite-dimensional space, it is crucial to provide an appropriate definition for the derivative of $\Phi$. In \cite{mou2022propagation}, the authors introduced the linear functional derivative of the measure-valued map $\Phi$, and also proved a chain rule. To apply their chain rule for compositions requires the existence, continuity, and growth estimates for the linear functional derivative of $\Phi$. Our argument instead studies the regularity of $f\circ\Phi$, so it is likely to work under weaker assumptions and more direct towards what is required in MFGC theory.
\end{remark}

\par Applying repeatedly the above proof, one can investigate the inheritance of higher order derivatives. We take the second order result as an example. The higher order result can be proved similarly.
\begin{corollary}\label{second order theorem}
    Suppose the assumptions in Theorem \ref{regularity theorem} hold. Assume further $\partial_a L\in C^2(\mathbb{R}^d\times\mathbb{R}^d\times\mathcal{P}_2(\mathbb{R}^d\times\mathbb{R}^d))$ with bounded first and second order derivatives. Suppose $f\in C^2(\mathcal{P}_2(\mathbb{R}^d\times\mathbb{R}^d))$ with uniformly bounded first and second order derivatives. Then $f\circ\Phi\in C^2(\mathcal{P}_2(\mathbb{R}^d\times\mathbb{R}^d))$, and all its derivatives are uniformly bounded.
\end{corollary}
\begin{proof}
    To consider the second order L-derivative of $f\circ\Phi$, we can further differentiate the representation formula \eqref{representation formula} established for $\partial_{\nu}(f\circ{\Phi})$. For this aim, we shall study the differentiability of $\beta(x,a,\rho)$ defined by \eqref{equation for beta}. From the regularity assumptions, we see that $\beta(\cdot,\cdot,\rho)\in C^1(\mathbb{R}^d\times\mathbb{R}^d)$ with bounded derivatives.
    \par Next we consider the differentiability of $\beta(x,a,\rho)$ in $\rho$. By formally differentiating \eqref{equation for beta} with respect to $\rho$, we can define a candidate for $\partial_{\rho}\beta$ by 
    \begin{equation}
    \begin{gathered}
        \partial_{\rho}\beta(x,a,\rho,\tilde{x},\tilde{a}):=V_{\rho}^{-1}\Big(\partial_{\rho\rho_2}f(\rho,\cdot,\cdot,\tilde{x},\tilde{a})-\partial_{\rho aa}L(\cdot,\cdot,\rho,\tilde{x},\tilde{a})\beta(\cdot,\cdot,\rho)\\
        -\int_{\mathbb{R}^{2d}}\partial_{\rho a\rho_2}L^{\top}(\bar{x},\bar{a},\rho,x,a,\tilde{x},\tilde{a})\beta(\bar{x},\bar{a},\rho)\,\rho(\mathrm{d}\bar{x},\mathrm{d}\bar{a})-\partial_{(\tilde{x},\tilde{a})}\big[\partial_{a\rho_2}L^{\top}(\tilde{x},\tilde{a},\rho,x,a)\beta(\tilde{x},\tilde{a},\rho)\big]\Big).
    \end{gathered}
    \end{equation}
    With a similar remainder argument to the proof of Theorem \ref{regularity theorem}, we can show that the above $\partial_{\rho}\beta$ is exactly the L-derivative of $\beta(x,a,\rho)$ in $\rho$, and $\beta(x,a,\rho)\in C^1(\mathbb{R}^d\times\mathbb{R}^d\times\mathcal{P}_2(\mathbb{R}^d\times\mathbb{R}^d))$ with bounded derivatives.
    \par Note that the right hand side of the first derivative \eqref{representation formula} is a continuously differentiable function in $(x,p)$ and $\rho=\Phi(\nu)$ with bounded derivatives. By Theorem \ref{regularity theorem}, we can conclude that $f\circ\Phi\in C^2(\mathcal{P}_2(\mathbb{R}^d\times\mathbb{R}^d))$, and all its derivatives are uniformly bounded.
\end{proof}

\begin{remark}\label{third order remark}
    Under the assumptions of Corollary \ref{second order theorem}, suppose further that $\partial_a L\in C^3$ and $f\in C^3$, with all their first, second, third-order derivatives uniformly bounded. Then $f\circ\Phi\in C^3$ with uniformly bounded derivatives.
    \par Indeed, Corollary \ref{second order theorem} gives $\beta\in C^1$. With the further regularity assumption, differentiating the equation \eqref{pointwise beta} shows that $\partial_x\beta,\partial_a\beta\in C^1$. Then by the same idea as in Corollary \ref{second order theorem}, we can conclude that $\beta\in C^2$ with uniformly bounded derivatives. Therefore, the representation of $\partial_{\nu}(f\circ\Phi)$ in Theorem \ref{regularity theorem}, viewed as a function of $(x,p,\rho)$ before setting $\rho=\Phi(\nu)$, is $C^2$ with uniformly bounded derivatives. Applying Corollary \ref{second order theorem} gives the result.
\end{remark}

\par When the data is not smooth enough, especially in measure, we can prove a stability result for $\Phi$ under $\mathrm{W}_1$-distance. In the later discussion, we shall see that this will provide the basis for the weak solution theory of MFGC master equation. 
\begin{theorem}\label{W1 theorem}
    Suppose Assumptions \ref{basic assumption}, \ref{growth assumption} and \ref{monotonicity assumption} hold. Then $\Phi$ is $\mathrm{W}_1$-Lipschitz continuous. That is, there exists $C>0$ such that for any $\nu_1,\nu_2\in\mathcal{P}_2(\mathbb{R}^d\times\mathbb{R}^d)$,
    \begin{equation}
        \mathrm{W}_1\big(\Phi(\nu_1),\Phi(\nu_2)\big)\leq C\mathrm{W}_1(\nu_1,\nu_2).
    \end{equation}
\end{theorem}
\begin{proof}
    For $i=1,2$, choose $X_i,P_i\in\mathbb{L}^2(\Omega;\mathbb{R}^d)$ such that $\nu_i=\mathcal{L}(X_i,P_i)$, and
    \begin{equation}
        \mathrm{W}_1(\nu_1,\nu_2)=\mathbb{E}\big[(|X_1-X_2|^2+|P_1-P_2|^2)^{\frac12}\big].
    \end{equation}
    Define $\rho_i:=\Phi(\nu_i),\,\alpha_i:=\partial_p H(X_i,P_i,\rho_i),\,\hat{\alpha}:=\partial_p H(X_2,P_2,\rho_1)$ and $\hat{\rho}:=\mathcal{L}\big(X_2,\hat{\alpha}\big)$. The monotonicity Assumption \ref{monotonicity assumption} implies that
    \begin{equation}\label{W1 proof inequality}
    \begin{aligned}
        &c_1\mathbb{E}[|\hat{\alpha}-\alpha_2|^2]\\
        \leq&\mathbb{E}\Big[\big\langle\partial_a L(X_2,\hat{\alpha},\hat{\rho})-\partial_a L(X_2,\alpha_2,\rho_2),\hat{\alpha}-\alpha_2\big\rangle\Big]\\
        =&\mathbb{E}\Big[\big\langle\partial_a L(X_2,\hat{\alpha},\hat{\rho})-\partial_a L(X_2,\hat{\alpha},\rho_1),\hat{\alpha}-\alpha_2\big\rangle\Big]\\
        \leq&C\mathrm{W}_1(\hat{\rho},\rho_1)\|\hat{\alpha}-\alpha_2\|_2,
    \end{aligned}
    \end{equation}
    which implies
    \begin{equation}
        \|\hat{\alpha}-\alpha_2\|_2\leq C\mathrm{W}_1(\hat{\rho},\rho_1)\leq C\mathbb{E}\big[(|X_1-X_2|^2+|P_1-P_2|^2)^{\frac12}\big].
    \end{equation}
    Moreover, the above inequality implies
    \begin{equation}
        \mathrm{W}_1(\hat{\rho},\rho_2)\leq\|\hat{\alpha}-\alpha_2\|_1\leq C\mathbb{E}\big[(|X_1-X_2|^2+|P_1-P_2|^2)^{\frac12}\big].
    \end{equation}
    Therefore, we conclude that
    \begin{equation}
    \begin{aligned}
        \mathrm{W}_1(\rho_1,\rho_2)\leq&\mathrm{W}_1(\rho_1,\hat{\rho})+\mathrm{W}_1(\hat{\rho},\rho_2)\\
        \leq&C\mathbb{E}\big[(|X_1-X_2|^2+|P_1-P_2|^2)^{\frac12}\big]\\
        =&C\mathrm{W}_1(\nu_1,\nu_2).
    \end{aligned}
    \end{equation}
\end{proof}
\par In fact, the strong displacement monotonicity condition in Assumption\ref{monotonicity assumption} can be slightly generalized, and the following weaker assumption can similarly lead to the existence, uniqueness, $\mathrm{W}_1$-stability, and inheritance of regularity.
\begin{assumption}\label{generalzied monotonicity assumption}
    There exists $c_1'>0$ and $C>0$ such that, for all $X\in\mathbb{L}^2(\Omega;\mathbb{R}^d)$, there exists a bounded invertible linear operator $B_X:\mathbb{L}^2(\Omega;\mathbb{R}^d)\rightarrow \mathbb{L}^2(\Omega;\mathbb{R}^d)$ satisfying $\|B_X\|+\|B_X^{-1}\|\leq C$ and for all $\alpha_1,\alpha_2\in \mathbb{L}^2(\Omega;\mathbb{R}^d)$,
    \begin{equation}
        \mathbb{E}\Big[\big\langle B_X\big(\partial_a L(X,\alpha_1,\mathcal{L}(X,\alpha_1))-\partial_a L(X,\alpha_2,\mathcal{L}(X,\alpha_2))\big),\alpha_1-\alpha_2\big\rangle\Big]\geq c_1'\mathbb{E}[|\alpha_1-\alpha_2|^2].
    \end{equation}
\end{assumption}
Under the generalized Assumption \ref{generalzied monotonicity assumption}, the results in this section can be proved by the same idea.
\begin{corollary}
    Suppose Assumptions \ref{basic assumption}, \ref{growth assumption} and \ref{generalzied monotonicity assumption} hold. Then the results in Theorem \ref{existence theorem}, \ref{regularity theorem} and \ref{W1 theorem} still hold.
\end{corollary}
\begin{proof}
    Fix $\nu=\mathcal{L}(X,P)$, consider the operator $T':\mathbb{L}^2(\Omega;\mathbb{R}^d)\rightarrow\mathbb{L}^2(\Omega;\mathbb{R}^d)$ defined by
    \begin{equation}
        T'(\alpha):=B_X\Big(\partial_a L\big(X,\alpha,\mathcal{L}(X,\alpha)\big)+P\Big).
    \end{equation}
    By Assumption, $T'$ is strongly monotone, then the invertibility of $B_X$ and the argument of Theorem \ref{existence theorem} give the unique fixed point. Note that \eqref{W1 proof inequality} still holds by the uniform boundedness of $B_X$, so the argument of Theorem \ref{W1 theorem} also applies.
    \par For Theorem \ref{regularity theorem}, we first note that inserting $B_X$ in \eqref{L2 estimate for alpha proof} also gives \eqref{L2 estimate for alpha}, with a different constant depending on $B_X$. Different from Assumption \ref{monotonicity assumption}, the generalized Assumption \ref{generalzied monotonicity assumption} gives that $B_X\circ U$ is invertible on $\mathbb{L}^2(\Omega;\mathbb{R}^d)$ and $\|(B_X\circ U)^{-1}\|_{2\rightarrow2}\leq (c_1')^{-1}$. Since $U^{-1}=(B_X\circ U)^{-1}\circ B_X$, we obtain $\|U^{-1}\|_{2\rightarrow2}\leq C$, then the rest of the argument in Theorem \ref{regularity theorem} applies.
\end{proof}
\begin{remark}
    The choice $B_X=I$ gives Assumption \ref{monotonicity assumption}. For nontrivial example of $B_X$, we can consider
    \begin{equation}
        B_X(\beta):=f(X)(\beta-2\mathbb{E}[\beta])
    \end{equation}
    for some measurable function $f$ satisfying $0<C_1\leq f(x)\leq C_2$. To see that Assumption \ref{generalzied monotonicity assumption} considers a wider class of Lagrangian than Assumption \ref{monotonicity assumption}, we take
    \begin{equation}
        L\big(x,a,\mathcal{L}(X,\alpha)\big)=\frac12|a|^2-2a\cdot\mathbb{E}[\alpha],
    \end{equation}
    which satisfies Assumptions \ref{basic assumption}, \ref{growth assumption} and Assumption \ref{generalzied monotonicity assumption} with $B_X=I-2\mathbb{E},\,c_1'=1$. However, it violates Assumption \ref{monotonicity assumption} even for constant controls.
\end{remark}

\section{Control-law contraction condition}
In this section, we shall prove that all the results in the last section also hold under the control-law contraction condition Assumption \ref{contraction assumption}. 
\par The existence and uniqueness of the solution to \eqref{fixed-point equation} follows from a standard Banach's contraction argument. We give it here for completeness.
\begin{theorem}
    Suppose Assumptions \ref{basic assumption}, \ref{growth assumption} and \ref{contraction assumption} hold. Then for any $\nu:=\mathcal{L}(X,P)\in\mathcal{P}_2(\mathbb{R}^d\times\mathbb{R}^d)$, the fixed-point equation \eqref{fixed-point equation} admits a unique solution $\rho\in\mathcal{P}_2(\mathbb{R}^d\times\mathbb{R}^d)$.
\end{theorem}
\begin{proof}
    For the given $\nu=\mathcal{L}(X,P)$, consider the operator $T_{X,P}:\mathbb{L}^2(\Omega;\mathbb{R}^d)\rightarrow\mathbb{L}^2(\Omega;\mathbb{R}^d)$ defined by
    \begin{equation}
        T_{X,P}(\alpha):=\partial_p H\big(X,P,\mathcal{L}(X,\alpha)\big).
    \end{equation}
    For any $\alpha_1,\alpha_2\in\mathbb{L}^2(\Omega;\mathbb{R}^d)$, Assumption \ref{contraction assumption} gives that
    \begin{equation}
        \|T_{X,P}(\alpha_1)-T_{X,P}(\alpha_2)\|_2\leq\kappa\|\alpha_1-\alpha_2\|_2.
    \end{equation}
    By Banach's fixed-point theorem, we obtain a unique $\alpha\in\mathbb{L}^2(\Omega;\mathbb{R}^d)$ satisfying $\alpha=\partial_p H\big(X,P,\mathcal{L}(X,\alpha)\big)$. Then the joint law $\rho:=\mathcal{L}(X,\alpha)$ solves \eqref{fixed-point equation}. 
    \par Conversely, for any solution $\rho'$ to \eqref{fixed-point equation}, we see that $\partial_p H(X,P,\rho')$ is a fixed point of $T_{X,P}$, so $\alpha=\partial_p H(X,P,\rho')$. Then we conclude
    \begin{equation}
        \rho'=\mathcal{L}\big(X,\partial_p H(X,P,\rho')\big)=\mathcal{L}(X,\alpha)=\rho,
    \end{equation}
    which implies the uniqueness.
\end{proof}

\par The $\mathrm{W}_1$-Lipschitz continuity of $\Phi$ also follows directly from the contraction condition.
\begin{theorem}\label{W1 theorem contraction}
    Suppose Assumptions \ref{basic assumption}, \ref{growth assumption} and \ref{contraction assumption} hold. Then $\Phi$ is $\mathrm{W}_1$-Lipschitz continuous. That is, there exists $C>0$ such that for any $\nu_1,\nu_2\in\mathcal{P}_2(\mathbb{R}^d\times\mathbb{R}^d)$,
    \begin{equation}
        \mathrm{W}_1\big(\Phi(\nu_1),\Phi(\nu_2)\big)\leq C\mathrm{W}_1(\nu_1,\nu_2).
    \end{equation}
\end{theorem}
\begin{proof}
    Recalling the notations in Theorem \ref{W1 theorem}, using Assumption \ref{contraction assumption}, we have
    \begin{equation}\label{control difference contraction}
    \begin{aligned}
        |\alpha_1-\alpha_2|
        \leq&|\partial_p H\big(X_1,P_1,\mathcal{L}(X_1,\alpha_1)\big)-\partial_p H\big(X_1,P_1,\mathcal{L}(X_1,\alpha_2)\big)|\\
        &+|\partial_p H\big(X_1,P_1,\mathcal{L}(X_1,\alpha_2)\big)-\partial_p H\big(X_2,P_2,\mathcal{L}(X_2,\alpha_2)\big)|\\
        \leq&\kappa\mathbb{E}[|\alpha_1-\alpha_2|]+C\mathbb{E}[|X_1-X_2|]+C(|X_1-X_2|+|P_1-P_2|),
    \end{aligned}
    \end{equation}
    which implies
    \begin{equation}
        \mathbb{E}[|\alpha_1-\alpha_2|]\leq C\mathbb{E}[|X_1-X_2|+|P_1-P_2|],
    \end{equation}
    and thus
    \begin{equation}
        \mathrm{W}_1(\rho_1,\rho_2)\leq\mathbb{E}\big[(|X_1-X_2|^2+|\alpha_1-\alpha_2|^2)^{\frac12}\big]\leq C\mathrm{W}_1(\nu_1,\nu_2).
    \end{equation}
\end{proof}
\par The inheritance of regularity can be proved similarly to Theorem \ref{regularity theorem}. The key is that the contraction condition also gives the invertibility and estimates of the operator $U$, as what we can obtain under the strong displacement monotonicity condition. To address the differences, we only rewrite the parts in the proof of Theorem \ref{regularity theorem}, which are implied by the monotonicity condition Assumption \ref{monotonicity assumption}, and derive them under the contraction condition Assumption \ref{contraction assumption}.
\begin{theorem}\label{regularity theorem contraction}
    Suppose Assumptions \ref{basic assumption}, \ref{growth assumption} and \ref{contraction assumption} hold. Suppose $L\in C^2(\mathbb{R}^d\times\mathbb{R}^d\times\mathcal{P}_2(\mathbb{R}^d\times\mathbb{R}^d))$ and $f\in C^1(\mathcal{P}_2(\mathbb{R}^d\times\mathbb{R}^d))$ with uniformly bounded $\partial_{\rho}f$. Then $f\circ\Phi\in C^1(\mathcal{P}_2(\mathbb{R}^d\times\mathbb{R}^d))$ with uniformly bounded derivative.
\end{theorem}
\begin{proof}
    We still consider the perturbation $(\delta X,\delta P)\in\mathbb{L}^2(\Omega;\mathbb{R}^d)\times\mathbb{L}^2(\Omega;\mathbb{R}^d)$ and the corresponding $\delta\alpha$. Taking $L^2$-norm in \eqref{control difference contraction}, we can obtain the same $L^2$-estimate \eqref{L2 estimate for alpha} under Assumption \ref{contraction assumption}.
    \par Next we shall derive the estimates for $U,V,U^{-1},V^{-1}$ defined in the proof of Theorem \ref{regularity theorem}. Recalling \eqref{define U}, we define another linear operator $K:\mathbb{L}^2(\Omega;\mathbb{R}^d)\rightarrow\mathbb{L}^2(\Omega;\mathbb{R}^d)$ by
    \begin{equation}
        K(\beta):=\big(\partial_{aa}L\big(X,\alpha,\mathcal{L}(X,\alpha)\big)\big)^{-1}\tilde{\mathbb{E}}\big[\partial_{a\rho_2}L\big(X,\alpha,\mathcal{L}(X,\alpha),\tilde{X},\tilde{\alpha}\big)\tilde{\beta}\big].
    \end{equation}
    Then we have
    \begin{equation}
        U(\beta)=\partial_{aa}L\big(X,\alpha,\mathcal{L}(X,\alpha)\big)[(I+K)(\beta)].
    \end{equation}
    By Legendre transform, we see that 
    \begin{equation}
        \partial_{p\rho}H(x,p,\rho,\tilde{x},\tilde{a})=-\big(\partial_{aa}L\big(x,\partial_p H(x,p,\rho),\rho\big)\big)^{-1}\partial_{a\rho}L\big(x,\partial_p H(x,p,\rho),\rho,\tilde{x},\tilde{a}\big),
    \end{equation}
    so \eqref{contraction inequality} implies that
    \begin{equation}
        \|K(\beta)\|_{\infty}\leq\kappa\|\beta\|_1.
    \end{equation}
    Therefore, $I+K$ is an invertible operator, and
    \begin{equation}
        U^{-1}(\gamma)=(I+K)^{-1}\big(\partial_{aa}L\big(\big(X,\alpha,\mathcal{L}(X,\alpha)\big)\big)^{-1}\gamma\big).
    \end{equation}
    Moreover, we have $\|U^{-1}\|_{2\rightarrow 2},\,\|U^{-1}\|_{1\rightarrow 1}\leq c_0^{-1}(1-\kappa)^{-1}$ and similar estimates for $V$.
    \par The last statement that uses the monotonicity condition in the proof of Theorem \ref{regularity theorem} is \eqref{difference beta and betan}. This can be replaced by
    \begin{equation}
    \begin{aligned}
        &\|\beta(X_n,\alpha_n,\rho_n)-\beta(X,\alpha,\rho)\|_2\\
        =&\|V_n^{-1}\big[\partial_{\rho_2}f(\rho_n,X_n,\alpha_n)-\partial_{\rho_2}f(\rho,X,\alpha)+(V-V_n)(\beta(X,\alpha,\rho))\big]\|_2\\
        \leq& c_0^{-1}(1-\kappa)^{-1}\Big(\|\partial_{\rho_2}f(\rho_n,X_n,\alpha_n)-\partial_{\rho_2}f(\rho,X,\alpha)\|_2+\|(V_n-V)(\beta(X,\alpha,\rho))\|_2\Big).
    \end{aligned}
    \end{equation}
    \par With the above replacement, the proof of Theorem \ref{regularity theorem} can work under Assumption \ref{contraction assumption}, and give the same representation formula for the L-derivative \eqref{representation formula}.
\end{proof}
\begin{remark}
    Neither the strong displacement monotonicity Assumption \ref{monotonicity assumption} nor the contraction Assumption \ref{contraction assumption} implies the other. Indeed, we take
    \begin{equation}
        L\big(x,a,\mathcal{L}(X,\alpha)\big)=\frac{1}{2}|a|^2+a\cdot\mathbb{E}[\alpha].
    \end{equation}
    It is clear that the above example satisfies Assumption \ref{monotonicity assumption} with $c_1=1$, and violates Assumption \ref{contraction assumption} even for constant controls.
    \par Conversely, we take a 2-dimensional example. Writing $a=(a^1,a^2),\,\alpha=(\alpha^1,\alpha^2)$, we set
    \begin{equation}
        L\big(x,a,\mathcal{L}(X,\alpha)\big)=\frac12|a^1|^2+4|a^2|^2+6\mathbb{E}[\alpha^1]a^2.
    \end{equation}
    We can compute that
    \begin{equation}
        \partial_a L=(a^1,8a^2+6\mathbb{E}[\alpha^1]),\quad\partial_p H=(-p^1,-\frac18 p^2-\frac34\mathbb{E}[\alpha^1]),
    \end{equation}
    so this example satisfies Assumption \ref{contraction assumption} with $\kappa=\frac34$. However, taking deterministic $\alpha=a$, we see that
    \begin{equation}
        \mathbb{E}\Big[\big\langle\partial_a L\big(X,\alpha,\mathcal{L}(X,\alpha)\big),\alpha\big\rangle\Big]=|a^1|^2+6a^1 a^2+8|a^2|^2,
    \end{equation}
    which can be negative at some $a=(-3,1)$, so this example cannot satisfy Assumption \ref{monotonicity assumption}.
\end{remark}

\section{Application to master equations}
\par Recall the $\widehat{H}(x,p,\nu)=H(x,p,\Phi(\nu))$ in the Introduction. With the inheritance of regularity property proved before, we may choose $f(\cdot)=H(x,p,\cdot)$ in Theorem \ref{regularity theorem}. Then $H$ has bounded derivatives implies $\widehat{H}$ has bounded derivatives so that the theory for classical solutions to MFGC master equation could be applied (see e.g. \cite{liu2026global}). Since the well-posedness result there is for non-degenerate idiosyncratic noise regime, we assume $\sigma>0$ throughout this section. We first propose a group of assumptions on the primitive data $G,L$ such that the assumptions in \cite{liu2026global} on the effective Hamiltonian $\widehat{H}$ are satisfied.
\begin{assumption}\label{classical assumption on primitive data}
    \begin{enumerate}[(i)]
        \item $L\in C^4(\mathbb{R}^d\times\mathbb{R}^d\times\mathcal{P}_2(\mathbb{R}^d\times\mathbb{R}^d))$. All derivatives of $\partial_a L$ up to order three are uniformly bounded. On every set $|a|\leq R$, all derivatives of $L$ up to order four are uniformly bounded. $G\in C^2(\mathbb{R}^d\times\mathcal{P}_2(\mathbb{R}^d))$, and all its first and second-order derivatives are uniformly bounded.
        \item There exists $C>0$ such that for all $(x,a,\rho)$, $|\partial_x L(x,a,\rho)|\leq C(1+|a|)$.
        \item There exists $0<m\leq M$ and $\bar{m}>0$ such that
        \begin{equation}
            mI_d\leq\partial_{aa}L\leq MI_d,\quad\|\partial_{a\rho_2}L\|_{\infty}\leq\bar{m}<\frac{m^2}{M+m}.
        \end{equation}
    \end{enumerate}
\end{assumption}
We also state the following two monotonicity conditions, known as Lasry-Lions monotonicity and displacement $\lambda$-monotonicity respectively, which are crucial to the global well-posedness of master equation.
\begin{assumption}\label{ll monotonicity application}
    For any $\mu_i\in\mathcal{P}_2(\mathbb{R}^d),\,\rho_i\in\mathcal{P}_2(\mathbb{R}^d\times\mathbb{R}^d),\,i=1,2$, $G$ and $L$ satisfy the Lasry-Lions monotonicity:
    \begin{equation}
        \int_{\mathbb{R}^d}[G(x,\mu_1)-G(x,\mu_2)]\,(\mu_1-\mu_2)(\mathrm{d}x)\geq 0,
    \end{equation}
    \begin{equation}
        \int_{\mathbb{R}^d\times\mathbb{R}^d}[L(x,a,\rho_1)-L(x,a,\rho_2)]\,(\rho_1-\rho_2)(\mathrm{d}x,\mathrm{d}a)\geq 0.
    \end{equation}
\end{assumption}
\begin{assumption}\label{disp monotonicity application}
     For some $\lambda\geq 0$ and any square-integrable random variables $X_i,\alpha_i$ with $\mathcal{L}(X_i)=\mu_i,\,\mathcal{L}(X_i,\alpha_i)=\rho_i,\,i=1,2$, $G$ and $L$ satisfy the displacement $\lambda$-monotonicity:
    \begin{equation}
        \mathbb{E}\big[\big\langle\partial_x G(X_1,\mu_1)-\partial_x G(X_2,\mu_2),X_1-X_2\big\rangle+\lambda|X_1-X_2|^2\big]\geq 0,
    \end{equation}
    \begin{equation}
    \begin{aligned}
        &\mathbb{E}[\big\langle\partial_x L(X_1,\alpha_1,\rho_1)-\partial_x L(X_2,\alpha_2,\rho_2),X_1-X_2\big\rangle]\\
        &+\mathbb{E}[\big\langle\partial_a L(X_1,\alpha_1,\rho_1)-\partial_a L(X_2,\alpha_2,\rho_2),\alpha_1-\alpha_2\big\rangle]\\
        &-2\lambda\mathbb{E}[\big\langle X_1-X_2,\alpha_1-\alpha_2\big\rangle]\geq 0.
    \end{aligned}
    \end{equation}
\end{assumption}
Now we obtain a complete global well-posedness result of classical solutions to MFGC master equation.
\begin{theorem}
    Let Assumption \ref{classical assumption on primitive data} hold. Assume further either Assumption \ref{ll monotonicity application} or Assumption \ref{disp monotonicity application} holds. Then the master equation \eqref{master equation} admits a unique solution $V$ with bounded $\partial_x V,\partial_{\mu}V,\partial_{xx}V,\partial_{x\mu}V$.
\end{theorem}
\begin{proof}
    It is clear that under Assumption \ref{classical assumption on primitive data}, Assumptions \ref{basic assumption} and \ref{growth assumption} hold. To see Assumption \ref{monotonicity assumption} also holds, we take square-integrable random variables $X,\alpha_1,\alpha_2$ and by Assumption \ref{classical assumption on primitive data}(iii), we have
    \begin{equation}
        |\partial_a L\big(x,a,\mathcal{L}(X,\alpha_1)\big)-\partial_a L\big(x,a,\mathcal{L}(X,\alpha_2)\big)|\leq\frac{m^2}{M+m}\mathbb{E}[|\alpha_1-\alpha_2|],
    \end{equation}
    which implies
    \begin{equation}
    \begin{aligned}
        &\mathbb{E}\Big[\big\langle\partial_a L\big(X,\alpha_1,\mathcal{L}(X,\alpha_1)\big)-\partial_a L\big(X,\alpha_2,\mathcal{L}(X,\alpha_2)\big),\alpha_1-\alpha_2\big\rangle\Big]\\
        \geq&m\mathbb{E}[|\alpha_1-\alpha_2|^2]-\frac{m^2}{M+m}\big(\mathbb{E}[|\alpha_1-\alpha_2|]\big)^2\\
        \geq&\frac{Mm}{M+m}\mathbb{E}[|\alpha_1-\alpha_2|^2].
    \end{aligned}
    \end{equation}
    Since the uniform convexity gives the unique minimizer $\partial_p H$, and Theorem \ref{existence theorem} gives the unique fixed point, the Assumption 2.2 in \cite{liu2026global} holds.
    \par By Assumption \ref{classical assumption on primitive data}(i), the duality gives that $H\in C^3(\mathbb{R}^d\times\mathbb{R}^d\times\mathcal{P}_2(\mathbb{R}^d\times\mathbb{R}^d))$ and on every $|p|\leq R$, all its derivatives up to order three are uniformly bounded. Therefore, we can apply the third-order inheritance property to $H(x,p,\cdot)$ (see Remark \ref{third order remark}), and conclude that $\widehat{H}\in C^3(\mathbb{R}^d\times\mathbb{R}^d\times\mathcal{P}_2(\mathbb{R}^d\times\mathbb{R}^d))$ and on every $|p|\leq R$, all its derivatives up to order three are uniformly bounded, which is exactly Assumptions 2.9(i) and 2.11(ii) in \cite{liu2026global}.
    \par It remains to verify Assumption 2.9(iii) in \cite{liu2026global} on the supremum of $\partial_{p\rho_2}\widehat{H}$. By Assumption \ref{classical assumption on primitive data}(iii) and the duality, we have $\|\partial_{p\nu_2}H\|_{\infty}\leq\bar{m}/m$. Setting $f(\cdot):=e\cdot\partial_p H(x,p,\cdot)$ in Theorem \ref{regularity theorem}, where $e$ is a unit vector, from \eqref{pointwise beta} we see that
    \begin{equation}
        \|\beta\|_{\infty}\leq\frac{1}{m}\big(\frac{\bar{m}}{m}+\bar{m}\|\beta\|_{\infty}\big),
    \end{equation}
    which implies $\|\beta\|_{\infty}\leq M^{-1}$. By the representation formula for derivatives \eqref{representation formula}, we have $\|\partial_{p\nu_2}\widehat{H}\|_{\infty}\leq M^{-1}$, which is exactly Assumption 2.9(iii) in \cite{liu2026global}.
    \par By Remark 3.5 and 3.10 in \cite{liu2026global}, Assumptions \ref{ll monotonicity application} and \ref{disp monotonicity application} imply the corresponding Lasry-Lions monotonicity and displacement $\lambda$-monotonicity imposed on $L$. Therefore, \cite[Theorem 6.2]{liu2026global} gives the global well-posedness of the master equation \eqref{master equation}.
\end{proof}

\begin{remark}
    In \cite{li2026unification}, the authors study MFGC master equation with only Lipschitz continuous data with the following assumption: there exists $c_2\in(0,c_0)$ such that for any ${x,a\in\mathbb{R}^d}$ and square-integrable random variables $X,\alpha_1,\alpha_2$,
        \begin{equation}
            |\partial_a L\big(x,a,\mathcal{L}(X,\alpha_1)\big)-\partial_a L\big(x,a,\mathcal{L}(X,\alpha_2)\big)|\leq c_2\mathbb{E}[|\alpha_1-\alpha_2|].
        \end{equation}
    This condition implies both the control-law contraction and strong displacement monotonicity under basic assumptions, and thus falls in our regime. Indeed, we can compute that
    \begin{equation}
    \begin{aligned}
        &c_0|\partial_p H\big(x,p,\mathcal{L}(X,\alpha_1)\big)-\partial_p H\big(x,p,\mathcal{L}(X,\alpha_2)\big)|\\
        \leq&\big|\partial_a L\big(x,\partial_p H\big(x,p,\mathcal{L}(X,\alpha_1)\big),\mathcal{L}(X,\alpha_1)\big)-\partial_a L\big(x,\partial_p H\big(x,p,\mathcal{L}(X,\alpha_2)\big),\mathcal{L}(X,\alpha_1)\big)\big|\\
        =&\big|\partial_a L\big(x,\partial_p H\big(x,p,\mathcal{L}(X,\alpha_2)\big),\mathcal{L}(X,\alpha_2)\big)-\partial_a L\big(x,\partial_p H\big(x,p,\mathcal{L}(X,\alpha_2)\big),\mathcal{L}(X,\alpha_1)\big)\big|\\
        \leq& c_2\mathbb{E}[|\alpha_1-\alpha_2|].
    \end{aligned}
    \end{equation}
    Then we conclude by choosing $\kappa:=c_2/c_0\in(0,1)$. On the other hand, for any square-integrable random variables $X,\alpha_1,\alpha_2$, we have
    \begin{equation}
        \mathbb{E}\Big[\big\langle\partial_a L\big(X,\alpha_1,\mathcal{L}(X,\alpha_1)\big)-\partial_a L\big(X,\alpha_2,\mathcal{L}(X,\alpha_1)\big),\alpha_1-\alpha_2\big\rangle\Big]\geq c_0\mathbb{E}[|\alpha_1-\alpha_2|^2],
    \end{equation}
    and
    \begin{equation}
    \begin{aligned}
        &\mathbb{E}\Big[\big\langle\partial_a L\big(X,\alpha_2,\mathcal{L}(X,\alpha_1)\big)-\partial_a L\big(X,\alpha_2,\mathcal{L}(X,\alpha_2)\big),\alpha_1-\alpha_2\big\rangle\Big]\\
        \geq&-c_2\mathbb{E}[|\alpha_1-\alpha_2|]^2\\
        \geq&-c_2\mathbb{E}[|\alpha_1-\alpha_2|^2].
    \end{aligned}
    \end{equation}
    Since $c_0>c_2$, we sum up the above two inequalities and conclude that Assumption \ref{monotonicity assumption} holds. Therefore, by Theorem \ref{W1 theorem} or \ref{W1 theorem contraction}, we see that $H$ is $\mathrm{W}_1$-Lipschitz in measure implies that $\widehat{H}$ is $\mathrm{W}_1$-Lipschitz in measure.
\end{remark}

\section*{Acknowledgment}
Mengzhen Li was supported by the National Natural Science Foundation of China (No. 12522122), the National Natural Science Foundation of China/Research Grants Council Joint Research Scheme (No. N\_CityU165/25). Huafu Liao was supported by National Key R\&D Program of China (No. 2023YFA1009200), the National Natural Science Foundation of China (Grant 12531009), Liaoning Revitalization Talents Program (Grant XLYCE2503058), and Natural Science Foundation of Liaoning Province (2026080070-JH3/107). Xintian Liu was supported by Liaoning Revitalization Talents Program (Grant XLYCE2503058). Chenchen Mou was supported by the National Natural Science Foundation of China (No. 12522122), the National Natural Science Foundation of China/Research Grants Council Joint Research Scheme (No. N\_CityU165/25), the General Research Fund of
the Research Grants Council (Nos. 11311422, 11303223).
\bibliographystyle{plain}
\bibliography{main}

\end{document}